\documentclass{article}

\usepackage[dvipdfmx]{graphicx}
\usepackage{amsmath}
\usepackage{amsthm,amssymb}

\def\supp{\mathrm{supp}\,}

\newtheorem{thm}{Theorem}[section]
\newtheorem{lem}[thm]{Lemma}
\newtheorem{prop}[thm]{Proposition}

\theoremstyle{remark} 
\newtheorem{remark}{Remark}[section]

\DeclareMathOperator{\esssup}{ess\sup}

\makeatletter
\@addtoreset{equation}{section}
\makeatother

\newcommand{\bbR}{\mathbb{R}}
\newcommand{\calK}{\mathcal{K}}
\newcommand{\calL}{\mathcal{L}}

\title{On the large-distance asymptotic structure of time-periodic
Navier-Stokes flows in 3D 
under forces with critical decay}

\begin{document}

\author{Kazuhiro Aoyama\\Graduate School of Mathematics, Nagoya University,\\ Nagoya 464-8602, Japan\\\texttt{m16001c@math.nagoya-u.ac.jp}}\date{}

\maketitle

\begin{abstract}
In this paper, we study the spatial asymptotic structure of time-periodic Navier-Stokes flows in the whole space and in exterior domains under forces with critical decay, to be pricise, with homogeneity of degree $(-3)$ asymptotically. The class of such forces covers the one in the existing litereture on this issue. It is proved that the leading term is given by a steady $(-1)$-homogeneous Navier-Stokes flow with a specified force being $(-3)$-homogeneous.


\end{abstract}

\section{Introduction}

Consider the time-periodic solutions to the incompressible Navier-Stokes equations
\begin{equation}\label{NSeq}
\left\{
\begin{aligned}
\partial_t u-\Delta u+\nabla p+(u\cdot\nabla)u&=f \\
\mathrm{div}\,u&=0
\end{aligned}
\right.
\end{equation}
in the whole space $\bbR^3$ and in exterior domains, where the velocity field $u=(u_1,u_2,u_3)$ and the pressure $p$ are unknowns, while $f$ is a given time-periodic force term. Our objective is to determine the leading term of the asymptotic expansion of the solution to \eqref{NSeq} for the case when $f$ is asymptotically homogeneous in space of degree $(-3)$. Here, $g$ is called homogeneous of degree $(-a)$ when it holds that $\lambda^a g(\lambda x)=g(x)$ for any $\lambda>0$ and $x\in\bbR^3\setminus\{0\}$. Precisely, we assume that $f$ is of the form
\begin{equation}\label{introforce}
f(t,x)=\phi f_0(x)+\mathrm{div} (\phi F_0)(x)+f_1(t,x)+\mathrm{div} F_1(t,x),
\end{equation}
where $f_0$ is a $(-3)$-homogeneous vector field satisfying $\int_{S^2}f_0\,d\omega=0$, $F_0$ is a $(-2)$-homogeneous tensor field, $f_1$ as well as $F_1$ decays faster than the critical rate, and $\phi\in C^\infty(\bbR^3)$ is a cut-off function such that
\begin{equation}\label{introphi}
\phi(x)=\left\{
\begin{aligned}
1\quad&(|x|>R+1),\\
0\quad&(|x|<R).
\end{aligned}\right. 
\end{equation}
Regarding this issue, Decaster and Iftimie \cite{Iftimie2017} studied the steady case with the force term \eqref{introforce}, where $F_0$ is absent. The external force of the form $\mathrm{div}(\phi F_0)$ in \eqref{introforce} can be viewed as a generalization of the one of the form $\phi f_0$ treated by \cite{Iftimie2017}, as we will explain later.

Finn \cite{Finn1965} constructed a unique steady solution to the boundary value problem for \eqref{NSeq} in exterior domains, which satisfies $u(x)=O(|x|^{-1})$ as $|x|\rightarrow\infty$ for small and time-independent force term $f$ with suitably rapid decay property. Solutions with such decay are called PR (physically reasonable) solutions. The decay rate $|x|^{-1}$ is the optimal one observed in general for steady solutions to \eqref{NSeq} in exterior domains and implies that the nonlinearity is balanced with the linear part. This fact makes it difficult to study the asymptotic structure of the solutions. Nazarov and Pileckas \cite{Nazarov2000} showed that the small PR solution $u$ is asymptotically $(-1)$-homogeneous, that is, there exists a $(-1)$-homogeneous vector field such that $u-v$ decays faster than $|x|^{-1}$ as long as $u$ is small enough. Later on, the leading term was deterimined to be one of Landau solutions by Korolev and \v Sver\'ak \cite{Korolev2011}. Kang, Miura and Tsai \cite{Tsai2012} extended the result of \cite{Korolev2011} to the time-periodic case.

Given $b\in\bbR^3\setminus\{0\}$, the Landau solution $U^b$ (\cite{Landau1944}) is a axisymmetric vector field about $\bbR b$ that fulfills the Navier-Stokes equation
\begin{equation}\label{Ubeq}
\left\{
\begin{aligned}
-\Delta U^b+\nabla P^b+(U^b\cdot\nabla)U^b&=b\delta \\
\mathrm{div}\, U^b&=0
\end{aligned}\right.
\quad\text{in $\bbR^3$},
\end{equation}
and it is explicitly described as
\begin{equation}\label{Landausolution}
U^b=\frac{2}{r}\Big(\frac{A^2-1}{(A-\cos\theta)^2}-1\Big)e_r-\frac{2\sin\theta}{r(A-\cos\theta)}e_\theta
\end{equation}
in the polar coordinate system $(r,\theta,\phi)$ with $b$ in the direction of the north pole, where the number $A$ is determined by $|b|=16\pi(A+\frac{1}{2}A^2\log\frac{A-1}{A+1}+\frac{4A}{3(A^2-1)})$, see also \cite{Xin1998} and \cite{Cannone2004}. Due to \v Sver\'ak \cite{Sverak2011}, every $(-1)$-homogeneous solution to \eqref{NSeq} with $f=0$ in $\bbR^3\setminus\{0\}$ is a Landau solution with some $b\in\bbR^3\setminus\{0\}$ which satisfies axial symmetry about $\bbR b$ and \eqref{Ubeq}. The leading term of each of steady and time-periodic flows due to \cite{Korolev2011, Tsai2012} mentioned in the previous paragraph is a paticular Landau solution $U^b$ with $b\in\bbR^3\setminus\{0\}$, which is given by the net-force  and by its time average over the period, respectively. 

Decaster and Iftimie \cite{Iftimie2017} verified that if the steady problem \eqref{NSeq} in $\bbR^3\setminus\{0\}$ with $f=f_0$ being $(-3)$-homogeneous admits a steady $(-1)$-homogeneous solution, then necessarily $\int_{S^2}f_0\,d\omega=0$. Let the time-independent force term $f$ possess the critical decay rate $|x|^{-3}$; to be precise, $f$ is of the form $f=\phi f_0+f_1$, where the $(-3)$-homogeneous vector field $f_0$ satisfies $\int_{S^2}f_0d\omega=0$, and $f_1$ decays faster than the critical rate, while $\phi$ is a cut-off function satisfying \eqref{introphi}. Then, it is shown in \cite{Iftimie2017} that there exists a unique $(-1)$-homogeneous solution $U_0$ to
\begin{equation}\label{IftimieU0eq}
\left\{
\begin{aligned}
-\Delta U_0+\nabla P_0+(U_0\cdot\nabla)U_0&=\mathrm{p.v.}f_0+b\delta \\
\mathrm{div}\, U_0&=0
\end{aligned}\right.
\quad\text{in $\bbR^3$}
\end{equation}
with $b=\int_{\bbR^3}f_1dx$, and that $U_0$ provides the leading term of the asymptotic expansion of the solution to \eqref{NSeq} with $f$ mentioned above.

In this paper, we study the asymptotic structure of time-periodic solutions to \eqref{NSeq} in the whole space and in exterior domains with the force term $f$ of the form \eqref{introforce} and generalize the result of \cite{Iftimie2017} in the sense that $f$ contains the other homogeneous term $\mathrm{div}\,F_0$ of divergence form which is comparable to $(-3)$-homogeneous vector field $f_0$ and that the terms $f_1$ and $F_1$ with faster decay are allowed to be time-periodic with the same period. We will show that if the data are sufficiently small, there exists a unique solution $u$ to \eqref{NSeq}, whose leading term is identified with a $(-1)$-homogeneous solution to 
\begin{equation}\label{introU0eq}
\left\{
\begin{aligned}
-\Delta U_0+\nabla P_0+(U_0\cdot\nabla)U_0&=\mathrm{p.v.}f_0+\mathrm{div}\,F_0+b\delta \\
\mathrm{div}\, U_0&=0
\end{aligned}\right.
\quad\text{in $\bbR^3$},
\end{equation}
where $b$ is given by $\frac{1}{T}\int_0^T\int_{\bbR^3}f_1\,dx\,dt$. A key ingredient is Lemma \ref{divlem}, which states that a $(-3)$-homogeneous scalar valued function $f$ with the condition $\int_{S^2} f\,d\omega=0$ can be written as the divergence form $f=\mathrm{div}\,F$ with some $(-2)$-homogeneous vector field $F$ fulfilling $x\cdot F(x)=0$ a.e. $\bbR^3$.  With this lemma at hand, our problem is reduced to the case $f_0=0$, in which we can avoid to estimate singular integrals. We will obtain the desired decay property of $u-U_0$ with faster rate than $|x|^{-1}$ by combining the estimate of $u-U$ with the one of $U-U_0$, where $U$ stands for the steady solution of $\eqref{NSeq}$ with the force term involving the time average of $f_1$ over the period, see section 5.

This paper consists of six sections. In section 2, we introduce some notation and then give the statement of three theorems for the whole space problem: Theorem 2.1, Theorem 2.2, and Theorem 2.3. Theorem 2.1 and Theorem 2.2 are concerned with the existence of a unique solution to \eqref{introU0eq} and \eqref{NSeq} with the forcing \eqref{introforce}, respectively. Theorem 2.3 is our main theorem on the asymptotic structure of the time-periodic solution. Preparatory lemmas are provided in section 3. Section 4 is devoted to the proof of Theorem 2.1 and Theorem 2.2. In section 5, we give the proof of Theorem 2.3. In the final section, we will study the asymptotic structure of Navier-Stokes flows in exterior domains with the aid of the our main theorems.

\section{Main theorem}
Let $a$ be a positive number. We introduce the following functional spaces:
\begin{equation*}
X_a:=\{f\in L^1_{\mathrm{loc}}(\mathbb{R}^3\setminus \{0\}); \esssup\displaylimits_{x\in\bbR^3\setminus\{0\}}|x|^a|f(x)|<\infty\},\ \|f\|_{X_a}:=\esssup\displaylimits_{x\in\bbR^3\setminus\{0\}}|x|^a|f(x)|,
\end{equation*}
and
\begin{equation*}
Y_a:=\{f\in L^1_{\mathrm{loc}}(\mathbb{R}^3); \esssup\displaylimits_{x\in\bbR^3}(1+|x|^a)|f(x)|<\infty\},\ \|f\|_{Y_a}:=\esssup\displaylimits_{x\in\bbR^3}(1+|x|^a)|f(x)|.
\end{equation*}
We also need the spaces of functions of $t$ with values in these spaces:
\begin{align*}
L^\infty X_a:=\{f:\bbR\rightarrow X_a;\esssup\displaylimits_{t\in \bbR} \|f(t)\|_{X_a}<\infty\},\ \|f\|_{L^\infty X_a}:=\esssup\displaylimits_{t\in\bbR}\|f(t)\|_{X_a},\\
L^\infty Y_a:=\{f:\bbR\rightarrow Y_a;\esssup\displaylimits_{t\in \bbR} \|f(t)\|_{Y_a}<\infty\},\ \|f\|_{L^\infty Y_a}:=\esssup\displaylimits_{t\in\bbR}\|f(t)\|_{Y_a}.
\end{align*}
We use the same symbol for denotig the function spaces of vector fields. 

A function $f \in L^1_{\mathrm{loc}}(\mathbb{R}^3\setminus \{0\})$ is said to be homogeneous of degree $(-a)$ if $f$ satisfies $f(x)=\lambda^a f(\lambda x)\ \text{a.e. on $\mathbb{R}^3$}$ for any $\lambda>0$. As shown in Lemma \ref{homotrace}, for every $f\in X_a$, the trace on the unit sphere $S^2$ is well defined; to be pricise, there exists $\tilde f\in L^\infty(S^2)$  such that $f(x)=|x|^{-a}\tilde f(x/|x|)\ \text{a.e. on $\mathbb{R}^3$}$. The integral of such $f$ can be defined as $\int_{S^2}f\,d\omega:=\int_{S^2}\tilde f\,d\omega$.

Recall that the velocity part of the fundamental solution of the stationary Stokes system
\begin{equation*}\label{SSeq}
\left\{
\begin{aligned}
-\Delta u+\nabla p&=f \\
\mathrm{div}\,u&=0
\end{aligned}
\right.\quad\text{in $\bbR^3$}
\end{equation*}
is given by
\begin{equation*}
K_{ij}(x)=\frac{1}{8\pi}\Big(\frac{\delta_{ij}}{|x|}+\frac{x_ix_j}{|x|^3}\Big).
\end{equation*}
We need also the velocity part of the fundamental solution of the nonstationary Stokes system
\begin{equation*}\label{NSSeq}
\left\{
\begin{aligned}
\partial_t u-\Delta u+\nabla p&=f \\
\mathrm{div}\,u&=0,
\end{aligned}
\right.\quad\text{in $\bbR\times\bbR^3$}
\end{equation*}
which is described as
\begin{equation}\label{fundsol}
\begin{aligned}
L_{ij}(t,x)&=G(t,x)\delta_{ij}+\frac{1}{4\pi}\partial_{i}\partial_j\int_{\bbR^3}\frac{G(t,y)}{|x-y|}dy\\
&=G(t,x)\delta_{ij}+H_{ij}(t,x)
\end{aligned}
\end{equation}
where $G$ stands for the heat kernel
\begin{align*}
G(t,x)&=\frac{1}{(4\pi t)^{\frac{3}{2}}}e^{-\frac{|x|^2}{4t}},
\end{align*}
and $H$ is given by
\begin{align*}
H_{ij}(t,x)&=\int^\infty_t\partial_i\partial_j  G(t,y)dy\\
&=\int^\infty_t\frac{e^{-\frac{|x|^2}{4s}}}{(4\pi s)^{\frac{3}{2}}}\Big(\frac{x_ix_j}{4s^2}-\frac{\delta_{ij}}{2s}\Big)ds.
\end{align*}
By using the latter representation of \eqref{fundsol}, it is easily verified that
\begin{equation}\label{Lest}
|D_x^l\partial_t^kL(t,x)|\leq c_{k,l}(\sqrt{t}+|x|)^{-3-2k-l}
\end{equation}
for all $k,l\in\mathbb{Z}_{\ge0}$, where $D_x$ denotes derivatives with respect to $x$.

Consider the system
\begin{equation}\label{U0eq}
\left\{
\begin{aligned}
-\Delta U_0+\nabla P_0+(U_0\cdot\nabla)U_0&=\mathrm{p.v.}f_0+\mathrm{div}\,F_0+b\delta \\
\mathrm{div}\, U_0&=0
\end{aligned}\right.
\quad\text{in $\bbR^3$},
\end{equation}
where
\begin{equation}\label{f0cond}
\text{$f_0\in X_3$ is a $(-3)$-homogeneous vector field satisfying $\int_{S^2} f_0\,d\omega=0$}
\end{equation}
and
\begin{equation}\label{F0bcond}
\text{$F_0\in X_2$, $b\in\bbR^3$  (constant vector).}
\end{equation}
By use of the fundamental solution for the stationary Stokes system, it can be converted into
\begin{equation}\label{altU0eq}
U_0(x)=\mathrm{p.v.}\int_{\bbR^3}K(x-y)f_0(y)dy+\int_{\bbR^3}\nabla K(x-y):(F_0-U_0\otimes U_0)(y)dy+bK(x),
\end{equation}
with $(Kf)_{i}=\sum_{1\leq j\leq3}K_{ij}f_j$ and $((\nabla K):F)_i=\sum_{1\leq j,k\leq3}(\partial_j K_{ki})F_{jk}$.
The integral of the first term of \eqref{altU0eq} is well-defined under the condition \eqref{f0cond} in the sense of Cauchy's principal value:
\begin{equation}\label{pvdef}
\mathrm{p.v.}\int_{\mathbb{R}^3}K(x-y)f_0(y)dy=\lim_{\epsilon\rightarrow0}\int_{|y|>\epsilon}K(x-y)f_0(y)dy.
\end{equation}
In this paper, a vector field $U_0$ satisfying \eqref{altU0eq} is called a solution to \eqref{U0eq}.

Our first theorem concerns the existence, uniqueness and homogeneity of solutions to \eqref{U0eq}.

\begin{thm}\label{U0extthm}
Suppose \eqref{f0cond} and \eqref{F0bcond}. There exist constants $\epsilon_1>0$ and $c_1>0$ such that if
\begin{equation*}
\|f_0\|_{X_3}+\|F_0\|_{X_2}+|b|<\epsilon_1,
\end{equation*}
then problem \eqref{U0eq} admits a unique solution $U_0\in X_1$ which satisfies
\begin{equation*}
|U_0(x)|\leq \frac{c_1}{|x|}(\|f_0\|_{X_3}+\|F_0\|_{X_2}+|b|),\quad x\in\bbR^3\setminus\{0\}.
\end{equation*}
If, in particular, $F_0$ is homogeneous of degree $(-2)$, then the solution $U_0$ is homogeneous of degree $(-1)$.
\end{thm}

\begin{remark}
\v Sver\'ak \cite{Sverak2011} showed That the Landau solution \eqref{Landausolution} is the only solution to \eqref{U0eq} with the forcing of the form $f=b\delta$ in the class of $(-1)$-homogeneous vector fields.
For the case where the forcing is of the form $f=f_0+b\delta$, the same result as Theorem \ref{U0extthm} was derived first by Decaster and Iftimie \cite[Theorem 2.3]{Iftimie2017}, who also proved that the condition $\int_{S^2} f_0\,d\omega=0$ is necessary for the existence of a homogeneous solution of degree $(-1)$ to \eqref{U0eq} which satisfies $\sup_{x\in \bbR^3\setminus\{0\}}|x||U(x)|<\infty$.
\end{remark}

We next consider the nonstationary Navier-Stokes equations in the whole space
\begin{equation}\label{wholeNSeq}
\left\{
\begin{aligned}
\partial_t u-\Delta u+\nabla p+(u\cdot\nabla)u&=f \\
\mathrm{div}\,u&=0
\end{aligned}
\right.\quad\text{in }\bbR\times\bbR^3
\end{equation}
with the force term \begin{equation}\label{NSforcing}
f(t,x)=\phi f_0(x)+\mathrm{div} (\phi F_0)(x)+f_1(t,x)+\mathrm{div}\, F_1(t,x),
\end{equation}
where $\phi\in C^\infty(\bbR^3)$ is a cut-off function satisfying \eqref{introphi},
$f_0$ fulfills \eqref{f0cond} and
\begin{equation}\label{forcecond}
F_0\in X_2,\quad f_1\in L^\infty Y_{3+\delta},\quad F_1\in L^\infty Y_{2+\delta}
\end{equation}
with $0<\delta<1$. As in the stationary problem, we can convert \eqref{wholeNSeq} into
\begin{align}\label{altNSeq}
u(t,x)=&\int_0^\infty\int_{\bbR^3}L(s,x-y)(\phi f_0(y)+f_1(t-s,y))dy\,ds\nonumber\\&+\int_0^\infty\int_{\bbR^3}\nabla L(s,x-y):(\phi F_0(y)+F_1(t-s,y)-u\otimes u(t-s,y))dy\,ds,
\end{align}
and a vector field $u$ is called a solution of \eqref{wholeNSeq} with forcing \eqref{NSforcing} when $u$ satisfies \eqref{altNSeq}.

Then the result on the existence of a unique solution to \eqref{wholeNSeq} with the pointwise decay at the rate of $|x|^{-1}$ reads as follows.
\begin{thm}\label{extthm}
Suppose \eqref{f0cond}. Assume that $f_1$, $F_0$ and $F_1$ satisfy \eqref{forcecond} for some $\delta\in(0,1)$. There exist constants $\epsilon_2>0$ and $c_2>0$ such that if the force term $f$ given by \eqref{NSforcing} satisfies
\begin{equation*}
\|f_0\|_{X_3}+\|F_0\|_{X_2}+\|f_1\|_{L^\infty Y_{3+\delta}}+\|F_1\|_{L^\infty Y_{2+\delta}}<\epsilon_2,
\end{equation*}
then problem \eqref{wholeNSeq} admits a unique solution $u\in L^\infty X_1$ with
\begin{equation*}
\esssup\displaylimits_{t\in \bbR}|u(t,x)|\leq \frac{c_2}{|x|}(\|f_0\|_{X_3}+\|F_0\|_{X_2}+\|f_1\|_{L^\infty Y_{3+\delta}}+\|F_1\|_{L^\infty Y_{2+\delta}}),\quad x\in\bbR^3\setminus\{0\}.
\end{equation*}
If, in particular, $f_1$ and $F_1$ are periodic in time with period $T>0$, then the soution $u$ is also periodic in time with the same period.
\end{thm}
\begin{remark}

When $f_1$ is independent of $t$ as well as $F_0=F_1=0$, Theorem \ref{extthm} was shown by Decaster and Iftimie \cite[Theorem 2.4]{Iftimie2017}. On the other hand, the case of $f_0=0$  is covered by Kang, Miura and Tsai \cite[Theorem 1.1]{Tsai2012}.

\end{remark}

We are now in a position to state our main theorem.

\begin{thm}\label{mainthm}
Let $\delta\in(0,1)$ and $T>0$. Suppose \eqref{f0cond}. Assume that $f_1$, $F_0$ and $F_1$ satisfy \eqref{forcecond} and that $F_0$ is homogeneous of degree $(-2)$. Let $\epsilon_1$ be the constant as in Theorem \ref{U0extthm} and $\epsilon_2$  the one as in Theorem \ref{extthm}. There exist constants $\epsilon_3\in(0,\min\{\epsilon_1,\epsilon_2\})$ and $c_3>0$ such that if the force term $f$ given by \eqref{NSforcing} satisfies
\begin{equation*}
\|f_0\|_{X_3}+\|F_0\|_{X_2}+\|f_1\|_{L^\infty Y_{3+\delta}}+\|F_1\|_{L^\infty Y_{2+\delta}}<\epsilon_3,
\end{equation*}
and if $f_1$ as well as $F_1$ is periodic in time with period $T$,
then the solution $u\in L^\infty X_1$ to \eqref{wholeNSeq} obtained in Theorem \ref{extthm} enjoys
\begin{equation*}
\esssup\displaylimits_{t\in \bbR}|u(t,x)-U_0(x)|\leq \frac{c_3}{|x|^{1+\delta}}(\|f_0\|_{X_3}+\|F_0\|_{X_2}+\|f_1\|_{L^\infty Y_{3+\delta}}+\|F_1\|_{L^\infty Y_{2+\delta}})\quad\text{for }|x|>1,
\end{equation*}
where $U_0$ is the $(-1)$-homogenious solution of \eqref{U0eq} obtained in Theorem \ref{U0extthm} with $b=\frac{1}{T}\int_0^T\int_{\bbR^3}f_1\,dx\,dt$.
\end{thm}
\begin{remark}
Korolev and \v Sver\'ak \cite{Korolev2011} first studied the steady case with the force term which decays at the rate $|x|^{-3-\delta}$, see also \cite{Hishida2018}. Later on, Kang, Miura and Tsai \cite{Tsai2012} extended this result to the time-periodic case. When the force term decays at the critical rate $|x|^{-3}$, Decaster and Iftimie\cite{Iftimie2017} showed the asymptotic structure for the force term expressed as $f=\phi f_0+f_1$ in \eqref{NSforcing}. Theorem \ref{mainthm} covers all these results.
\end{remark} 
Various constants are denoted by $C$, which may change from line to line.

\section{Preliminaries}

We first recall some standard decay estimates of solutions to the stationary and nonstationary Stokes systems.
For a steady vector field $f$ and tensor one $F$ with suitable regularity and decay properties, we set
\begin{align*}
 \mathcal{K}_1f(x)&:=\int_{\bbR^3}K(x-y)f(y)dy,\\
 \mathcal{K}_2F(x)&:=\int_{\bbR^3}\nabla K(x-y):F(y)dy.
 \end{align*}
Similary, for a time dependent vector field $f$ and tensor one $F$ with suitable properties, we set
 \begin{align*}
 \mathcal{L}_1f(t,x)&:=\int_0^\infty\int_{\bbR^3}L(s,x-y)f(t-s,y)dy\,ds, \\
 \mathcal{L}_2F(t,x)&:=\int_0^\infty\int_{\bbR^3}\nabla L(s,x-y):F(t-s,y)dy\,ds.
 \end{align*}
Lemma \ref{tokuiest} below gives some estimates for these operators. When $\delta>0$, \eqref{est3} below was showed by \cite{Tsai2012} under the assumption $\int_0^\infty\int_{\bbR^3}f\,dx\,dt=0$. For later use, it is enough to deduce \eqref{est3} when $\int_0^\infty f\,dt=0$ for almost all $x$. Since its proof is considerably simpler than the one in \cite{Tsai2012}, and since our result covers the case $\delta=0$ as well, we give it for completeness.

\begin{lem}\label{tokuiest}
\begin{enumerate}
\item Let $\delta>0$ and suppose $f\in Y_{3+\delta}$. Then $\calK_1f\in Y_1$ and there exists a constant $c_{\delta}>0$ such that $\|\calK_1 f\|_{Y_1}\leq c_{\delta}\|f\|_{Y_{3+\delta}}$.
\item Let $\delta>0$ and suppose $f\in L^\infty Y_{3+\delta}$. Then $\calL_1 f\in L^\infty Y_{1}$, and there exists a constant $c_{\delta}>0$ such that $\|\calL_1 f\|_{L^\infty Y_1}\leq c_{\delta}\|f\|_{L^\infty Y_{3+\delta}}$.
\item Let $0\leq\delta\leq2$ and $T>0$. Suppose that $f\in L^\infty Y_{3+\delta}$ is periodic in time with period $T>0$ and that $f$ satisfies $\int_0^T f(t,x)dt=0$ for almost all $x$, then we have $\calL_1 f\in Y_{1+\delta}$. Moreover, there exists a constant $c_{\delta,T}>0$ such that 
\begin{equation}\label{est3}
\|\calL_1f\|_{L^\infty Y_{1+\delta}}\leq c_{\delta,T}\|f\|_{L^\infty Y_{3+\delta}}.
\end{equation}
\item Let $0\leq\delta<1$ and suppose $F\in X_{2+\delta}$. Then $\calK_2F\in X_{1+\delta}$, and there exists a constant $c_{\delta}>0$ such that $\|\calK_2 F\|_{X_{1+\delta}}\leq c_{\delta}\|F\|_{X_{2+\delta}}$.
\item Let $0\leq\delta<1$ and suppose $F\in L^\infty X_{2+\delta}$. Then $\calL_1F\in L^\infty X_{1+\delta}$, and there exists a constant $c_{\delta}>0$ such that $\|\calL_2 F\|_{L^\infty X_{1+\delta}}\leq c_{\delta}\|F\|_{L^\infty X_{2+\delta}}$.
\end{enumerate}
\end{lem}
\begin{proof}
Since
\begin{equation*}
K(x)=\int_0^\infty L(t,x)dt,
\end{equation*}
we have $\calL_1f=\calK_1 f$ and $\calL_2F=\calK_2F$ when $f$ and $F$ are independent of t. Therefore (i) and (iv) are corollary of (ii) and (v), respectively. We may omit the proof of (ii) and (v) because it is quite standard.

We now prove (iii). We devide the integral region of $\calL_1f$ into two parts:
\begin{equation}\label{IJ}
\mathcal{L}_1 f=\int_0^\infty\int_{|y|<\frac{|x|}{2}}+\int_0^\infty\int_{|y|\geq\frac{|x|}{2}}
=:I+J.
\end{equation}
We first estimate $I$. From the periodicity of $f$ and the condition $\int_0^T f(t,y)dt=0$, we get

\begin{align*}
I&=\sum_{n=0}^\infty\int_{nT}^{(n+1)T}\int_{|y|<\frac{|x|}{2}}L(s,x-y)f(t-s,y)dy\,ds\\
&=\sum_{n=0}^\infty\int_{nT}^{(n+1)T}\int_{|y|<\frac{|x|}{2}}(L(s,x-y)-L((n+1/2)T,x-y))f(t-s,y)dy\,ds.
\end{align*}
Using
\begin{align*}
L(s,x-y)-L&((n+1/2)T,x-y)\\
&=(s-(n+1/2)T))\int_0^1\partial_t L(\theta s+(1-\theta)(n+1/2)T,x-y)d\theta
\end{align*}
and \eqref{Lest}, we obtain
\begin{align*}
|I|&\leq\sum_{n=0}^\infty\int_{nT}^{(n+1)T}\int_{|y|<\frac{|x|}{2}}|L(s,x-y)-L((n+1/2)T,x-y)||f(t-s,y)|dyds  \\
&\leq\sum_{n=0}^\infty\int_{nT}^{(n+1)T}\int_{|y|<\frac{|x|}{2}}|s-(n+1/2)T|\\&\quad\times\int_0^1\frac{c}{(\sqrt{\theta s+(1-\theta)(n+1/2)T}+|x-y|)^5}d\theta\frac{1}{1+|y|^{3+\delta}}dyds\|f\|_{L^\infty Y_{3+\delta}}.
\end{align*}
Since 
\begin{equation*}
|s-(n+1/2)T|\leq T/2,\quad \theta s+(1-\theta)(n+1/2)T\geq\frac{s}{2}
\end{equation*}
for all $n$, and since $|x-y|\geq|x|/2$ in this integral region, we find
\begin{align*}
|I|&\leq c\int_0^\infty\int_{|y|<\frac{|x|}{2}}\frac{1}{(\sqrt s+|x|)^5}\frac{1}{1+|y|^{3+\delta}}dy\,ds\|f\|_{L^\infty Y_{3+\delta}}\\
&=\frac{c}{|x|^3}\int_0^\infty\frac{ds}{(\sqrt{s}+1)^5}\int_{|y|<\frac{|x|}{2}}\frac{1}{1+|y|^{3+\delta}}dy\,ds\|f\|_{L^\infty Y_{3+\delta}}\\
&\leq\left\{\begin{aligned}\frac{c}{|x|^3}\|f\|_{L^\infty Y_{3+\delta}}\quad(\delta>0),\\c\frac{\log|x|}{|x|^3}\|f\|_{L^\infty Y_{3+\delta}}\quad(\delta=0).\end{aligned}\right.
\end{align*}
Combining this estimate with
\begin{equation*}
|I|\leq\frac{c}{1+|x|}\|f\|_{L^\infty Y_{3+\delta}},\quad |J|\leq \frac{c}{1+|x|^{1+\delta}}\|f\|_{L^\infty Y_{3+\delta}}
\end{equation*}
which are obtained in the proof of (ii), we conclude
\begin{equation*}
|\mathcal L_1 f(t,x)|\leq \frac{c}{1+|x|^{1+\delta}}\|f\|_{L^\infty Y_{3+\delta}},
\end{equation*}
as long as $0\leq\delta\leq2$.
\end{proof}

The rest of this section is devoted to the proof of the following: For any $(-3)$-homogeneous function $f$ which has a vanishing integral on the unit sphere, there exists a homogeneous vector field $F$ of degree $(-2)$ such that $f=\mathrm{div}\,F$, see Lemma \ref{divlem}. Before that,  we discuss the restriction of homogeneous functions to the unit sphere.

\begin{lem}\label{homotrace}
Let $a\in\mathbb{R}$, and let $f\in X_a$ be a homogeneous function of degree $(-a)$. Then there exists a function $g\in L^\infty(S^2)$ such that $f(x)=|x|^{-a} g(|x|^{-1}x)\ \mathrm{a.e.}$ $\bbR^3$, and that $\|f\|_{X_a}=\|g\|_{L^\infty(S^2)}$.
\end{lem}
\begin{proof}
Let $\phi(x)=\phi(|x|)\in C^\infty_0(\mathbb{R}^3\setminus\{0\})$ be a radial function such that
$\int_0^\infty\phi(r)r^{-a+2}dr=1$. For $(-a)$-homogeneous function $f\in X_a$ and $\psi\in C^\infty(S^2)$, we define $(f,\psi)_{S^2}$ by
\begin{equation*}
(f,\psi)_{S^2}:=\int_{\mathbb{R}^3} f\phi\psi\,dx,
\end{equation*}
where the right-hand side is independent of the way to choose $\phi$ (see \cite[§3.2]{Hormander2003}). We can easily verify that the linear functional $\psi\mapsto(f,\psi)_{S^2}$ satisfy the inequality
\begin{equation*}
|(f,\psi)_{S^2}|\leq \|f\|_{X_a}\|\psi\|_{L^1(S^2)}
\end{equation*}
for all $\psi\in L^1(S^2)$.

Since $(L^1(S^2))'=L^\infty(S^2)$, there exists a function $g\in L^\infty(S^2)$ such that $(f,\psi)_{S^2}=\int_{S^2}g\psi\ d\omega$. Let $\tilde f(x)=|x|^{-a}g(|x|^{-1}x)$ for $x\in\mathbb{R}^3\setminus\{0\}$. Then, for each radial function $\varphi\in C^\infty_0(\mathbb{R}^3\setminus\{0\})$ and $\psi\in C^\infty(S^2)$, we use Fubini's theorem to get
\begin{align*}
\int_{\mathbb{R}^3}\tilde f\varphi\psi\,dx&=\int_0^\infty\varphi(r)r^{-a+2}\,dr\int_{S^2}g\psi\,d\omega\\
&=\int_0^\infty\varphi(r)r^{-a+2}\,dr(f,\psi)_{S^2}.
\end{align*}
Since $\phi:=(\int_0^\infty\varphi(r)r^{-a+2}\,dr)^{-1}\varphi$ satisfies $\int_0^\infty\phi r^{-a+2}\,dr=1$, by the definition of $(f,\psi)_{S^2}$, we find
\begin{align}
\int_{\mathbb{R}^3}\tilde f\varphi\psi\,dx&=\int_0^\infty\varphi(r)r^{-a+2}\,dr\int_{\mathbb{R}^3}f\phi\psi\,dx \notag \\
&=\int_{\mathbb{R}^3}f\varphi\psi\,dx. \label{homotracepr1}
\end{align}

Let $K\subset\bbR^3\setminus\{0\}$ be a compact set, and let $\epsilon>0$ be a positive number. By Lemma \ref{kinji}, there exist some numbers $\{a_n\}_{1\leq n\leq N}$, radial functions $\{\varphi_n\}_{1\leq n\leq N}\subset C_0^\infty(\bbR^3\setminus\{0\})$, and smooth functions $\{\psi_n\}_{1\leq n\leq N}\subset C^\infty(S^2)$ such that
\begin{equation*}
\int_{\bbR^3}\Big|\mathrm{sgn}(\tilde f-f)\chi_{K}-\sum_{n=1}^Na_n\varphi_n\psi_n\Big|dx<\epsilon,
\end{equation*} 
where $\chi_K$ is the characteristic function of $K$. Then it follows from \eqref{homotracepr1} that
\begin{align*}
\int_K|\tilde f-f|dx&=\int_{\bbR^3}(\tilde f-f)\Big(\mathrm{sgn}(\tilde f-f)\chi_K-\sum_{n=1}^Na_n\varphi_n\psi_n\Big)dx+\int_{\bbR^3}(\tilde f-f)\sum_{n=1}^Na_n\varphi_n\psi_ndx\\
&\leq c\epsilon.
\end{align*}
Since $\epsilon>0$ is arbitrary, we get $\int_K|\tilde f-f|dx=0$ for any compact set $K\subset \bbR^3\setminus\{0\}$. Therefore, $f(x)=\tilde f(x)=|x|^{-a}g(|x|^{-1}x)\ \mathrm{a.e.}$, and it is clear that $\|f\|_{X_a}=\|\tilde f\|_{X_a}=\|g\|_{L^\infty(S^2)}$. The proof is complete.
\end{proof}

We hereafter use the same symbol $f$ for its restriction the unit sphere. 

\begin{lem}\label{divlem}
Let $f\in X_3$ be a scalar valued $(-3)$-homogeneous function and fulfill $\int_{S^2}f\,d\omega=0$. Then there exists a homogeneous vector field $F\in X_2$ of degree $(-2)$ satisfying
\begin{equation}\label{0normal}
F(x)\cdot x=0\quad\text{a.e. $\mathbb R^3$},
\end{equation}
\begin{equation}\label{divest}
\|F\|_{X_2}\leq c\|f\|_{X_3}
\end{equation}
for some constant $c>0$, and 
\begin{equation}\label{weakFeq1}
-\int_{\bbR^3}F\cdot\nabla\varphi\,dx=\int_{\bbR^3}f\varphi\,dx
\end{equation}
for any $\varphi\in C^\infty_0(\mathbb{R}^3\setminus\{0\})$. Moreover, $F$ satisfies
\begin{equation}\label{weakFeq2}
-\int_{\bbR^3}F\cdot\nabla\varphi\,dx=\mathrm{p.v.}\int_{\bbR^3}f\varphi\,dx
\end{equation}
for any $\varphi\in C^\infty_0(\bbR^3)$.
\end{lem}
\begin{proof}
Given a $(-3)$-homogeneous function $f\in X_3$ satisfying $\int_{S^2}f\,d\omega=0$, we intend to find a required vector field $F$ of the form
\begin{equation}\label{Fcomponent}
F(r,\theta,\phi)=\frac{1}{r^2}(F_r(\theta,\phi)e_r+F_\theta(\theta,\phi) e_\theta+F_\phi (\theta,\phi)e_\phi)
\end{equation}
with 
\begin{align*}
e_r&=(\sin\theta\cos\phi,\sin\theta\sin\phi,\cos\theta),\\
e_\theta&=(\cos\theta\cos\phi,\cos\theta\sin\phi,-\sin\theta),\\
e_\phi&=(-\sin\phi,\cos\phi,0),
\end{align*}
being the orthonormal basis for the polar coordinate system $(r,\theta,\phi)$, where we may take $F_r=0$ because of \eqref{0normal}. By a short calculation, we get
\begin{equation*}
\int_{\bbR^3}F\cdot\nabla\varphi\,dx=\int_{\bbR^3}\Big(\frac{1}{r^3}F_\theta\partial_\theta\varphi+\frac{1}{r^3\sin\theta}F_\phi\partial_\phi\varphi\Big)dx.
\end{equation*}
Hence, taking a particular test function of the form $\varphi(r\omega)=\varphi_1(r)\varphi_2(\omega)$ with $\varphi_1\in C_0^\infty((0,\infty))$ and $\varphi_2\in C^\infty(S^2)$, we can rewrite \eqref{weakFeq1} as
\begin{equation}\label{divweakform}
\begin{aligned}
-\int_0^\infty\frac{\varphi_1(r)}{r}dr\int_{[0,\pi]\times[0,2\pi]}((\sin\theta) F_\theta&\partial_\theta\varphi_2+F_\phi\partial_\phi\varphi_2)d\theta d\phi \\
&=\int_0^\infty\frac{\varphi_1(r)}{r}dr\int_{[0,\pi]\times[0,2\pi]}(\sin\theta) f\varphi_2\,d\theta d\phi.
\end{aligned}
\end{equation}
By Lemma \ref{kinji}, one can recover \eqref{weakFeq1} from \eqref{divweakform}. In view of \eqref{divweakform}, our problem is reduced to finding $F_\theta,\,F_\phi\in L^\infty (S^2)$ satisfying
\begin{equation}\label{weakplaneeq}
-\int_{[0,\pi]\times[0,2\pi]}((\sin\theta) F_\theta\partial_\theta\varphi+F_\phi\partial_\phi\varphi)d\theta d\phi=\int_{[0,\pi]\times[0,2\pi]}(\sin\theta) f\varphi\,d\theta d\phi
\end{equation}
for all $\varphi\in C^\infty(S^2)$. We see that \eqref{weakplaneeq} is the weak formulation of the equation
\begin{equation}\label{planeeq}
\partial_\theta((\sin\theta) F_\theta)+\partial_\phi F_\phi=(\sin\theta)f,\quad(\theta,\phi)\in(0,\pi)\times(0,2\pi)\\
\end{equation}
subject to
\begin{equation}\label{divcond}
F_\phi(\theta,0)=F_\phi(\theta,2\pi),\quad\theta\in(0,\pi).
\end{equation}
Note that $f$ can be regarded as a $L^\infty$ function over $S^2$ due to Lemma \ref{homotrace} and that the condition $\int_{S^2}f\,d\omega=0$ is necessary for the existence of solutions to \eqref{planeeq} and \eqref{divcond}.

Among many solutions, we look for a particular solution with $F_\theta$ independent of $\phi$. We then observe that the pair of
\begin{equation}\label{Fformula}
\begin{aligned}
F_\theta(\theta)&=\frac{1}{2\pi}\frac{1}{\sin\theta}\int_0^\theta\int_0^{2\pi}(\sin s) f(s,t)dt\,ds,\\
F_\phi(\theta,\phi)&=\sin\theta \int_0^\phi f(\theta,t)\,dt-\frac{\phi}{2\pi}\sin\theta\int_0^{2\pi}f(\theta,t)dt
\end{aligned}
\end{equation}
is a solution to \eqref{planeeq}.  By the condition $\int_{S^2}f\,d\omega=0$, we have
\begin{equation*}
\int_0^\theta\int_0^{2\pi}(\sin s)f(s,t)dt\,ds=\int_\theta^{\pi}\int_0^{2\pi}(\sin s)f(s,t)dt\,ds,
\end{equation*}
yielding
\begin{align*}
|F_\theta(\theta)|&\leq\min\Big\{\frac{1-\cos\theta}{\sin\theta},\frac{1+\cos\theta}{\sin\theta}\Big\}\|f\|_{L^\infty(S^2)}\\
&\leq C\|f\|_{X_3}
\end{align*}
since we know $\|f\|_{X_3}=\|f\|_{L^\infty(S^2)}$ from Lemma \ref{homotrace}. It is easily seen that $\|F_\phi\|_{L^\infty(S^2)}\leq C\|f\|_{X_3}$. In view of \eqref{Fcomponent}, those estimates imply \eqref{divest}. Since
\begin{align*}
\partial_\theta ((\sin \theta)F_\theta(\theta))&=\frac{\sin\theta}{2\pi}\int_0^{2\pi}f(\theta,t)dt,\\
\partial_\phi F_\phi(\theta,\phi)&=(\sin\theta) f(\theta,\phi)-\frac{1}{2\pi}\sin\theta\int_0^{2\pi}f(\theta.t)dt
\end{align*}
are in $L^\infty(S^2)$, we are allowed to derive \eqref{weakplaneeq} from \eqref{planeeq}. 

It remains to prove \eqref{weakFeq2}. We take a radial and nondecreasing cut-off function $\chi_\epsilon(x)=\chi_\epsilon(|x|)\in C^\infty(\bbR^3)$ with values in $[0,1]$ such that $\chi_\epsilon(x)=0$ if $|x|<\epsilon$ and $\chi_\epsilon(x)=1$ if $|x|>2\epsilon$. Let $\varphi\in C_0^\infty(\bbR^3)$. Since $\chi_\epsilon\varphi\in C_0^\infty(\bbR^3\setminus\{0\})$, it follows from \eqref{weakFeq2} that
\begin{equation}\label{divv}
-\int_{\bbR^3}F\cdot((\nabla\chi_\epsilon)\varphi+\chi_\epsilon(\nabla\varphi))dx=\int_{\bbR^3}f\chi_\epsilon\varphi\,dx.
\end{equation}
The first term of the left-hand side of \eqref{divv} can be written as
\begin{equation*}
\int_{\bbR^3}F\cdot(\nabla\chi_\epsilon)\varphi\,dx=\int_\epsilon^{2\epsilon}\frac{d\chi_\epsilon}{dr}(r)\int_{S^2}\omega\cdot F(\omega)\varphi(r\omega)d\omega\,dr.
\end{equation*}
Since $\omega \cdot F(\omega)=0\text{ a.e. }S^2$, we get
\begin{equation*}
\int_{\bbR^3}F\cdot(\nabla\chi_\epsilon)\varphi\,dx=0.
\end{equation*}
As for the second term of the left-hand side of \eqref{divv}, Lebesgue's convergence theorem implies that
\begin{equation*}
\lim_{\epsilon\rightarrow0}\int_{\bbR^3}F\cdot(\nabla\varphi)\chi_\epsilon\,dx=\int_{\bbR^3}F\cdot\nabla\varphi\,dx.
\end{equation*} 
Finally, we can easily verify that
\begin{align*}
\lim_{\epsilon\rightarrow0}\int_{\bbR^3}f\chi_\epsilon\varphi\,dx&=\lim_{\epsilon\rightarrow0}\int_{|x|>\epsilon}f\varphi\,dx.\\
&=\mathrm{p.v.}\,\int_{\bbR^3}f\varphi\,dx.
\end{align*}
This completes the proof.
\end{proof}
\begin{remark}
Our solution $F$ satisfies $x\cdot F(x)=0$ for a.e. $x\in\bbR^3$, while the necessary condition in order that \eqref{weakFeq1} holds true is $\int_{S^2} \omega\cdot F(\omega)d\omega=0$ because of $\int_{S^2} f(\omega)d\omega=0$. For the proof of \eqref{weakFeq2}, we have used $\omega\cdot F(\omega)=0$. Nevertheless we deal with the left-hand side of \eqref{weakFeq2} under the condition $\int_{S^2} \omega\cdot F(\omega)d\omega=0$. Indeed, for any positive number $\delta>0$, there exists $\epsilon>0$ such that if $|x|<2\epsilon$, then $|\varphi(x)-\varphi(0)|<\delta$ and 
\begin{align*}
\Big|\int_{\bbR^3}F\cdot(\nabla\chi_\epsilon)\varphi\,dx\Big|&=\Big|\int_\epsilon^{2\epsilon}\frac{d\chi_\epsilon}{dr}(r)\int_{S^2}\omega\cdot F(\omega)(\varphi(r\omega)-\varphi(0))d\omega\,dr\Big|\\
&\leq\int_\epsilon^{2\epsilon}\frac{d\chi_\epsilon}{dr}(r)\int_{S^2}|\omega\cdot F(\omega)||\varphi(r\omega)-\varphi(0)|d\omega\,dr\\
&\leq c\delta\|F\|_{L^\infty(S^2)}
\end{align*}
since $0\leq\frac{d\chi_\epsilon}{dr}\leq c\epsilon^{-1}$. This implies 
\begin{equation*}
\lim_{\epsilon\rightarrow0}\int_{\bbR^3}F\cdot(\nabla\chi_\epsilon)\varphi\,dx=0.
\end{equation*}
\end{remark}

\section{Proof of Theorem \ref{U0extthm} and Theorem \ref{extthm}}

In this section, we prove Theorem \ref{U0extthm} and Theorem \ref{extthm} on the existence of a unique solution for \eqref{U0eq} and \eqref{wholeNSeq} respectively. 

\begin{proof}[Proof of Theorem \ref{U0extthm}]
Let $f_0\in X_3$ satisfy \eqref{f0cond}. Let $F_0\in X_2$ and $b\in\bbR^3$. By Lemma \ref{divlem}, there exists a homogeneous tensor field $G_0\in X_2$ of degree $(-2)$ satisfying $\mathrm{p.v.}f_0=\mathrm{div}\,G_0$ in the sense of distributions and 
\begin{equation*}\label{F_0}
\|G_0\|_{X_2}\leq d_0\|f_0\|_{X_3}
\end{equation*}
for some constant $d_0>0$. Since
\begin{equation*}
\mathrm{p.v.}\int_{\bbR^3}K(x-y)f_0(y)\,dy=\int_{\bbR^3}\nabla K(x-y):G_0(y)\,dy,
\end{equation*}
our problem \eqref{altU0eq} can be rewritten as
\begin{equation*}\label{rewritealtU0eq}
U_0(x)=\int_{\bbR^3}\nabla K(x-y):(F_0+G_0-U_0\otimes U_0)(y)dy+bK(x).
\end{equation*}
In what follows, we may thus assume $f_0=0$.

Set the complete metric space
\begin{equation*}
\mathcal{A}:=\{w\in X_1;\ \|w\|_{X_1}\leq \gamma(\|F_0\|_{X_2}+|b|)\}
\end{equation*}
equipped with
\begin{equation*}
d_{\mathcal{A}}(w,\tilde w):=\|w-\tilde w\|_{X_1},
\end{equation*}
where the constant $\gamma>0$ is to be determined later. We intend to look for a fixed point of the mapping
\begin{equation*}
\Phi w:=bK+\mathcal{K}_2(F_0-w\otimes w)\quad\text{for $w\in\mathcal{A}$}.
\end{equation*}
We will show that there exist constants $\gamma,\,\epsilon>0$ such that if $\|F_0\|_{X_2}+|b|<\epsilon$, then $\Phi$ is contractive from $\mathcal A$ into $\mathcal A$.  

It is obvious that
\begin{equation*}
|K(x)|\leq d_1|x|^{-1}\quad \text{for }x\in\bbR^3\setminus\{0\}
\end{equation*}
for some constant $d_1>0$. From Lemma \ref{tokuiest} (iv), it follows that
\begin{equation*}
|\mathcal{K}_2(F_0(x)-w\otimes w(x))|\leq\frac{d_2}{|x|}(\|F_0\|_{X_2}+\|w\|_{X_1}^2)\quad \text{for }x\in\bbR^3\setminus\{0\}
\end{equation*}
for some constant $d_2>0$.
Therefore, we obtain  
\begin{equation*}
\|\Phi w\|_{X_1}\leq d_1|b|+d_2(\|F_0\|_{X_2}+\|w\|_{X_1}^2),
\end{equation*}
yielding
\begin{equation*}
\|\Phi w\|_{X_1}\leq (d_1+d_2)(\|F_0\|_{X_2}+|b|)+d_2\gamma^2(\|F_0\|_{X_2}+|b|)^2
\end{equation*}
for all $w\in\mathcal A$. Similarly, we get
\begin{equation*}
\|\Phi w-\Phi \tilde{w}\|_{X_1}\leq2d_2\gamma(\|F_0\|_{X_2}+|b|)\|w-\tilde{w}\|_{X_1}
\end{equation*}
for all $w,\,\tilde w\in\mathcal A$. Setting 
\begin{equation*}
\gamma=2(d_1+d_2),\quad\epsilon=\frac{1}{8d_2(d_1+d_2)}
\end{equation*}
so that $(d_1+d_2)+d_2\gamma^2\epsilon<\gamma$ and $2d_2\gamma\epsilon<1$, we see that $\Phi$ is a contraction mapping if $\|F_0\|_{X_2}+|b|<\epsilon$. Thus, $\Phi$ has a unique fixed point $U_0\in\mathcal A$. This completes the proof of the first part of the theorem.

Assume in particular that $F_0$ is homogeneous of degree $(-2)$, and let $U_0\in\mathcal{A}$ be the unique solution to \eqref{U0eq} obtained above. Then the vector field $x\mapsto tU_0(tx)$ is also a solution to \eqref{U0eq} for any $t>0$. By the uniqueness of solutions, we have $U_0(x)=tU_0(tx)$ a.e. $\bbR^3$, that is, $U_0$ is homogeneous of degree $(-1)$.

\end{proof}

\begin{proof}[Proof of Theorem \ref{extthm}]
Let $f_0\in X_3$ satisfy \eqref{f0cond}, and let $f_1$, $F_0$ and $F_1$ fulfill \eqref{forcecond}. Since we know from Lemma \ref{divlem} that $\mathrm{p.v.}f_0=\mathrm{div}\,G_0$ with some $(-2)$-homogeneous tensor field $G_0\in X_2$, hence the force is rewriten as
\begin{equation*}
\phi f_0+\mathrm{div}\,(\phi F_0)+f_1+\mathrm{div}\,F_1=\mathrm{div}\,\{\phi(F_0+G_0)\}+f_1-(\nabla\phi)\cdot G_0+ \mathrm{div}\, F_1.
\end{equation*}
It thus sufficies to prove the case $f_0=0$. 

We write $\|f_1,F_0,F_1\|:=\|F_0\|_{X_2}+\|f_1\|_{L^\infty Y_{3+\delta}}+\|F_1\|_{L^\infty Y_{2+\delta}}$ for convinience, and set the complete metric space
\begin{equation*}
\mathcal{A}:=\{w\in L^\infty X_1;\ \|w\|_{L^\infty X_1}\leq \gamma\|f_1,F_0,F_1\|\}
\end{equation*}
endowed with
\begin{equation*}
\quad d_{\mathcal{A}}(w,\tilde w):=\|w-\tilde w\|_{L^\infty X_1}.
\end{equation*}
Then the problem is reduced to finding a fixed point $u\in\mathcal{A}$ of the mapping $\Phi w:=\mathcal L_1f_1+\mathcal K_2 F_0+\mathcal L_2(F_1-w\otimes w)$. By Lemma \ref{tokuiest} (ii), (iv) and (v), we have
\begin{align*}
\|\Phi w\|_{L^\infty X_1}&\leq d_1\|f_1,F_0,F_1\|+d_2\|w\|_{L^\infty X_1}^2\\
&\leq d_1\|f_1,F_0,F_1\|+d_2\gamma^2\|f_1,F_0,F_1\|^2
\end{align*}
and
\begin{align*}
\|\Phi w-\Phi \tilde w\|_{L^\infty X_1}&\leq2d_2\gamma\|f_1,F_0,F_1\|\,\|w-\tilde w\|_{L^\infty X_1}
\end{align*}
for all $w,\,\tilde w\in\mathcal{A}$ with some constants $d_1,\,d_2>0$. From these estimates,  we can find a solution $u\in\mathcal{A}$ in the same way as in the proof of Theorem \ref{U0extthm}. 

Assume in particular that $f_1$ and $F_1$ are periodic in time with period $T>0$ and let $u$ be the unique solution to \eqref{wholeNSeq} obtained above. Since the vector field $(t,x)\mapsto u(t+T,x)$ is also a solution to \eqref{wholeNSeq}, it follows from the uniqueness that $u(t,x)=u(t+T,x)\ \text{a.e.}\ \bbR\times\bbR^3$, that is, $u$ is periodic in time with period $T>0$. The proof is complete.
\end{proof}

\section{Proof of Theorem \ref{mainthm}}

This section is devoted to the proof of Theorem \ref{mainthm} on the asymptotic structure of the solution to \eqref{wholeNSeq}. We begin with the following lemma on uniqueness of solutions for the system 
\begin{equation}\label{uniqueeq}
\left\{\begin{aligned}
\partial_t w-\Delta w+\nabla p+(w\cdot\nabla)U+(V\cdot\nabla)w&=0 \\
\mathrm{div}\,w&=0
\end{aligned}\right.\quad\text{in $\bbR\times\bbR^3$},
\end{equation}
which is converted into
\begin{equation}\label{uniqueequation2}
w=-\mathcal L_2(w\otimes U+V\otimes w). 
\end{equation}
As mentioned in section 2, the solution to \eqref{uniqueeq} is defined by the the one of \eqref{uniqueequation2}.

\begin{lem}\label{uniquelem}
There exists a constant $\epsilon>0$ such that if the vector fields $U,\,V\in L^\infty X_1$ satisfy
\begin{equation*}
\|U\|_{L^\infty X_1}+\|V\|_{L^\infty X_1}<\epsilon,
\end{equation*}
then the only solution $w$ to \eqref{uniqueeq} within $L^\infty X_1$ is $w=0$.
\end{lem}
\begin{proof}
By Lemma \ref{tokuiest} (v), we have
\begin{align*}
\|w\|_{L^\infty X_1}&\leq c\|w\otimes U+V\otimes w\|_{L^\infty X_2}\\
&\leq c_0(\|U\|_{L^\infty X_1}+\|V\|_{L^\infty X_1})\|w\|_{L^\infty X_1}.
\end{align*}
Let $\epsilon<c_0^{-1}$. From the estimate above, we see that $\|U\|_{L^\infty X_1}+\|V\|_{L^\infty X_1}<\epsilon$ implies $w=0$.
\end{proof}

Let $f_0$ satisfy \eqref{f0cond}. Assume that $f_1$, $F_0$ and $F_1$ fullfill \eqref{forcecond}, and that $F_0$ is homogeneous of degree $(-2)$. We also assume that $f_1$ and $F_1$ are periodic in time with period $T>0$.  Due to Lemma \ref{divlem}, it sufficies to prove Theorem \ref{mainthm} for the case $f_0=0$. By Theorem \ref{extthm}, there exists a unique solution $u\in L^\infty X_1$ to \eqref{wholeNSeq} which satisfies
\begin{equation}
\|u\|_{L^\infty X_1}\leq c_0(\|F_0\|_{X_2}+\|f_1\|_{L^\infty Y_{3+\delta}}+\|F_1\|_{L^\infty Y_{2+\delta}})\label{uestimate}.
\end{equation}
We prove Theorem \ref{mainthm} in the following way: Consider the solution U to the steady problem
\begin{equation}\label{Ueq}
\left\{
\begin{aligned}
-\Delta U+\nabla P+(U\cdot\nabla)U&=\bar{f_1}+\mathrm{div}\,(\phi F_0) \\
\mathrm{div}\,U&=0
\end{aligned}
\right.\quad\text{in $\bbR^3$},
\end{equation}
where $\bar{f_1}(x):=\frac{1}{T}\int_0^Tf_1(t,x)\,dt$, and the solution $U_0$ to \eqref{U0eq} with $b=\int_{\bbR^3}\bar{f_1}\,dx$. Note that $\|\bar f_1\|_{Y_{3+\delta}}\leq \|f_1\|_{L^\infty Y_{3+\delta}}$ and that  $|b|\leq c_*\|f_1\|_{L^\infty Y_{3+\delta}}$. We intend to estimate $u-U$ and $U-U_0$, respectively, and then we will combine them to obtain the estimate of $u-U_0=u-U+U-U_0$. By Theorem \ref{U0extthm} and Theorem \ref{extthm}, under the condition $\|F_0\|_{X_2}+\| f_1\|_{L^\infty Y_{3+\delta}}<\min\{\frac{\epsilon_1}{1+c_*},\epsilon_2\}$, there exist a unique $(-1)$-homogeneous solution $U_0\in X_1$ to \eqref{U0eq} and a unique solution $U\in X_1$ to \eqref{Ueq} satisfying
\begin{align}
\|U\|_{X_1}&\leq c_2(\|F_0\|_{X_2}+\|f_1\|_{L^\infty Y_{3+\delta}})\label{Uestimate},\\
\|U_0\|_{X_1}&\leq c_3(\|F_0\|_{X_2}+\|f_1\|_{L^\infty Y_{3+\delta}}),\label{U0estimate}
\end{align}
where $\epsilon_1,\,\epsilon_2,\,c_1$, and $c_2>0$ are the constants in those theorems. The procedure consisting of two steps would make our proof clearer. In each step, the corresponding external force generates better decay of $U-U_0$ and $u-U$, see \eqref{statlemest1} and \eqref{u-Uestimate1} below. In particular, in order to obtain the latter estimate, one can make use of $\int_0^T(f_1-\bar f_1)dt=0$ for almost all $x$, so that Lemma \ref{tokuiest} is applicable.

First, let us consider $U-U_0$.
\begin{prop}
Let $U$ and $U_0$ be as above. Then we have
\begin{equation}\label{U-U0estimate}
\|U-U_0\|_{L^\infty X_{1+\delta}}\leq c(\|F_0\|_{X_2}+\|f_1\|_{L^\infty Y_{3+\delta}}).
\end{equation}
\end{prop}
\begin{proof}
Let $P_0$ be the pressure associated with $U_0$. Then the pair $v=U-U_0$ and $q=P-P_0$ satisfies
\begin{equation*}\label{u-U0eq}
\left\{
\begin{aligned}
-\Delta v+\nabla q+\mathrm{div}(v\otimes v+U_0\otimes v+v\otimes U_0)&=\mathrm{div}((\phi-1) F_0)+\bar f_1-b\delta \\
\mathrm{div}\,U&=0
\end{aligned}
\right.\quad\text{in $\bbR^3$},
\end{equation*}
which is converted into
\begin{align*}
v&=\mathcal{K}_1\bar f_1-bK+\mathcal{K}_2\big[(\phi-1)F_0-v\otimes v-U_0\otimes v-v\otimes U_0\big].
\end{align*}
Let $\gamma>0$ be a constant that will be determined later, and set the complete metric space
\begin{equation*}
\mathcal{A}:=\{w\in X_1\cap X_{1+\delta};\|w\|_{X_1\cap X_{1+\delta}}\leq\gamma(\|F_0\|_{X_2}+\|f_1\|_{L^\infty Y_{3+\delta}})\}
\end{equation*}
equipped with
\begin{equation*}
d_{\mathcal{A}}(w,\tilde w):=\|w-\tilde w\|_{X_1\cap X_{1+\delta}}
\end{equation*}
and the mapping
\begin{equation*}
\Phi w:=\mathcal{K}_1\bar f_1-bK+\mathcal{K}_2\big[(\phi-1)F_0-w\otimes w-U_0\otimes w-w\otimes U_0\big].
\end{equation*}
We now show that there exist constants $\gamma,\,\epsilon>0$ such that if $\|F_0\|_{X_2}+\|f_1\|_{L^\infty Y_{3+\delta}}<\epsilon$, then $\Phi$ is a contraction mapping from $\mathcal A$ into $\mathcal A$. From Lemma \ref{tokuiest} (i), we have
\begin{align*}
|\mathcal K_1\bar f_1(x)-bK(x)|&\leq|\mathcal K_1\bar f_1(x)|+|bK(x)|\\
&\leq \frac{c}{|x|}\|f_1\|_{L^\infty Y_{3+\delta}}\quad \text{for }x\in\bbR^3\setminus\{0\}.
\end{align*}
A key observation is that
\begin{equation}\label{keyobservation}
|\mathcal K_1\bar f_1(x)-bK(x)|\leq \frac{c}{|x|^{1+\delta}}\|f_1\|_{L^\infty Y_{3+\delta}}\quad \text{for }x\in\bbR^3\setminus\{0\},
\end{equation}
yielding
\begin{equation}\label{statlemest1}
\|\mathcal K_1\bar f_1-bK\|_{X_1\cap X_{1+\delta}}\leq d_1\|f_1\|_{L^\infty Y_{3+\delta}}
\end{equation}
for some constant $d_1>0$.
In fact, we have
\begin{align*}
\mathcal K_1\bar f_1(x)-bK(x)&=\int_{\bbR^3}(K(x-y)-K(x))\bar{f_1}(y)\,dy.
\end{align*}
It is easy to see that
\begin{align*}
\int_{|y|>\frac{|x|}{2}}|K(x-y)-K(x)||\bar{f_1}(y)|\,dy\leq\frac{c}{|x|^{1+\delta}}\|f_1\|_{L^\infty Y_{3+\delta}}.
\end{align*}
Our main task is to estimate the integral on the bounded region $|y|\leq|x|/2$ around the origin. Since
\begin{align*}
|K(x-y)-K(y)|&=\Big|(-y)\cdot\int_0^1(\nabla K)(x-\theta y)d\theta\Big|\\
&\leq c|y||x|^{-2}
\end{align*}
for $|y|\leq|x|/2$, we have
\begin{align*}
\int_{|y|\leq\frac{|x|}{2}}|K(x-y)-K(x)||\bar{f_1}(y)|\,dy&\leq \frac{c}{|x|^2}\int_{|y|\leq\frac{|x|}{2}}\frac{|y|}{1+|y|^{3+\delta}}dy\|f_1\|_{L^\infty Y_{3+\delta}}\\
&\leq \frac{c}{|x|^{1+\delta}}\|f_1\|_{L^\infty Y_{3+\delta}},\quad x\in\bbR^3\setminus\{0\},
\end{align*}
which implies \eqref{keyobservation}.

It follows from Lemma \ref{tokuiest} (iv) that
\begin{align*}
\big\|\mathcal{K}_2&\big[(\phi-1)F-w\otimes w-U_0\otimes w-w\otimes U_0\big]\big\|_{X_1\cap X_{1+\delta}}\\
&\leq c\|(\phi-1)F_0-w\otimes w-U_0\otimes w-w\otimes U_0\|_{X_2\cap X_{2+\delta}}\\
&\leq c(\|F_0\|_{X_2}+\|w\|_{X_{1}}\|w\|_{X_1\cap X_{1+\delta}}+\|U_0\|_{X_1}\|w\|_{X_1\cap X_{1+\delta}}).
\end{align*}
By \eqref{U0estimate}, there is a constant $d_2>0$ such that
\begin{align}
\|\mathcal{K}_2\{(\phi-1)F_0-w&\otimes w-U_0\otimes w-w\otimes U_0\}\|_{X_1\cap X_{1+\delta}}\notag\\&\leq d_2\big(\|F_0\|_{X_2}+(\gamma^2+\gamma)\big)(\|F_0\|_{X_2}+\|f_1\|_{L^\infty Y_{3+\delta}})^2\label{statlemest2}
\end{align}
for all $w\in\mathcal A$. From \eqref{statlemest1} and \eqref{statlemest2}, we get
\begin{equation*}
\|\Phi w\|_{X_1\cap X_{1+\delta}}\leq (d_1+d_2)(\|F_0\|_{X_2}+\|f_1\|_{L^\infty Y_{3+\delta}})+d_2(\gamma^2+\gamma)(\|F_0\|_{X_2}+\|f_1\|_{L^\infty Y_{3+\delta}})^2.
\end{equation*}
Similarly, we obtain
\begin{equation*}
\|\Phi w-\Phi \tilde w\|_{X_1\cap X_{1+\delta}}\leq d_2(2\gamma+1)(\|F_0\|_{X_2}+\|f_1\|_{L^\infty Y_{3+\delta}})\|w-\tilde w\|_{X_1\cap X_{1+\delta}}
\end{equation*}
for all $w,\,\tilde{w}\in\mathcal A$. Set
\begin{equation*}
\gamma=2(d_1+d_2),\quad\epsilon=\frac{1}{2d_2(4d_1+4d_2+1)}\Big(=\frac{1}{2d_2(2\gamma+1)}\Big)
\end{equation*}
so that $d_1+d_2+d_2(\gamma^2+\gamma)\epsilon<\gamma$, $d_2(2\gamma+1)=2^{-1}\epsilon<1$. Then $\Phi$ is indeed contractive from $\mathcal A$ into $\mathcal A$ provided that $\|F_0\|_{X_2}+\|f_1\|_{L^\infty Y_{3+\delta}}<\epsilon$. We thus obtain a unique fixed point $v\in\mathcal A$ of $\Phi$.

We have to identify $v$ with $U-U_0$. The vector field $w=v-U+U_0$ satisfies
\begin{equation}\label{U-U0equation}
\left\{
\begin{aligned}
-\Delta w+\nabla q+\mathrm{div}(w\otimes U+(v+U_0)\otimes w)&=0 \\
\mathrm{div}\,w&=0
\end{aligned}
\right.\quad\text{in $\bbR^3$}.
\end{equation}
From $v\in\mathcal A$ as well as \eqref{Uestimate}--\eqref{U0estimate} it follows that
\begin{equation*}
\|U\|_{X_1}+\|v+U_0\|_{X_1}\leq(\gamma+c_2+c_3)(\|f_1\|_{L^\infty Y_{3+\delta}}+\|F_0\|_{X_2}).
\end{equation*}
By choosing the data small enough, we can apply Lemma \ref{uniquelem} to \eqref{U-U0equation} and deduce that the only solution within $X_1$ is $w=0$. We thus obtain $v=U-U_0$. The proof is complete.
\end{proof}

\begin{proof}[Proof of Theorem \ref{mainthm}]
It remains to investigate $v=u-U$. Then $v$ and $q=p-P$ satisfy the following system:
\begin{equation*}\label{veq3}
\left\{
\begin{aligned}
\partial_t v-\Delta v+\nabla q+\mathrm{div}(v\otimes v+U\otimes v+v\otimes U)&=f_1-\bar{f_1}+\mathrm{div}\, F_1 \\
\mathrm{div}\,U&=0
\end{aligned}
\right.\quad\text{in $\bbR\times\bbR^3$},
\end{equation*} 
which is converted into
\begin{align*}
v=\mathcal L_1(f_1-\bar f_1)+\mathcal L_2(F_1-v\otimes v-U\otimes v-v\otimes U)=:\Phi v.
\end{align*}
We look for a fixed point $v$ of the mapping $\Phi$ in the complete metric space
\begin{equation*}
\mathcal{A}:=\{w\in L^\infty X_1\cap L^\infty X_{1+\delta};\|w\|_{L^\infty X_1\cap L^\infty X_{1+\delta}}\leq\gamma(\|F_0\|_{X_2}+\|f_1\|_{L^\infty Y_{3+\delta}}+\|F_1\|_{L^\infty Y_{2+\delta}})\}
\end{equation*}
equipped with
\begin{equation*}
d_{\mathcal A}(w,\tilde{w}):=\|w-\tilde{w}\|_{L^\infty X_1\cap L^\infty X_{1+\delta}}.
\end{equation*}

Since $\int_0^T(f_1-\bar f_1)dt=0$, we find from Lemma \ref{tokuiest} (ii) and (iii) that
\begin{align}\label{u-Uestimate1}
\|\mathcal L_1(f_1-\bar f_1)(x)\|_{L^\infty X_1\cap L^\infty X_{1+\delta}}\leq d_1\|f_1\|_{L^\infty Y_{3+\delta}}
\end{align}
for some constant $d_1>0$.
From Lemma \ref{tokuiest} (v), $w\in \mathcal A$, and \eqref{Uestimate}, it follows that
\begin{align}\label{}
\|\mathcal L_2(F_1-&w\otimes w-U\otimes w-w\otimes U)\|_{L^\infty X_1\cap L^\infty X_{1+\delta}}\notag\\&\leq c(\|F_1\|_{L^\infty Y_{2+\delta}}+\|w\|_{L^\infty X_1}\|w\|_{L^\infty X_1\cap L^\infty X_{1+\delta}}+\|U\|_{X_1}\|w\|_{L^\infty X_1\cap L^\infty X_{1+\delta}})\notag\\
\label{u-Uestimate2}&\leq d_2\big(\|F_1\|_{L^\infty Y_{2+\delta}}+(\gamma^2+\gamma)(\|F_0\|_{X_2}+\|f_1\|_{L^\infty Y_{3+\delta}}+\|F_1\|_{L^\infty Y_{2+\delta}})^2\big)
\end{align}
for some constant $d_2>0$.
By \eqref{u-Uestimate1} and \eqref{u-Uestimate2}, we have
\begin{align*}
\|\Phi w\|_{L^\infty X_1\cap L^\infty X_{1+\delta}}\leq (d_1+&d_2)(\|f_1\|_{L^\infty Y_{3+\delta}}+\|F_1\|_{L^\infty Y_{2+\delta}})\\&+d_2(\gamma^2+\gamma)(\|F_0\|_{X_2}+\|f_1\|_{L^\infty X_{3+\delta}}+\|F_1\|_{L^\infty Y_{2+\delta}})^2
\end{align*}
for all $w\in\mathcal A$. Similarly we are led to
\begin{align*}
\|\Phi w-\Phi\tilde w&\|_{L^\infty X_1\cap L^\infty X_{1+\delta}}\\
&\leq d_2(2\gamma+1)(\|F_0\|_{X_2}+\|f_1\|_{L^\infty X_{3+\delta}}+\|F_1\|_{L^\infty Y_{2+\delta}})\|w-\tilde w\|_{L^\infty X_1\cap L^\infty X_{1+\delta}}
\end{align*}
for all $w$, $\tilde w\in\mathcal A$. From these estimates, we can choose $\gamma>0$ and $\epsilon>0$ in the similar way to the proof of Propsition \ref{U-U0estimate} so that if $\|F_0\|_{X_2}+\|f_1\|_{L^\infty Y_{3+\delta}}+\|F_1\|_{L^\infty Y_{2+\delta}}<\epsilon$, then $\Phi$ is a contraction mapping from $\mathcal{A}$ into $\mathcal A$. Thus, a unique fixed point $v\in\mathcal A$ provide us with the solution.

 We have to identify $v$ with $u-U$. The vector field $w=v-u+U$ satisfies
\begin{equation}\label{v-u+Uequation}
\left\{
\begin{aligned}
\partial_t w-\Delta w+\nabla q+\mathrm{div}(w\otimes u+(v+U)\otimes w)&=0 \\
\mathrm{div}\,w&=0
\end{aligned}
\right.\quad\text{in $\bbR\times\bbR^3$}.
\end{equation} 
From $v\in\mathcal A$ as well as \eqref{uestimate}--\eqref{Uestimate} it follows that
\begin{equation*}
\|u\|_{X_1}+\|v+U\|_{X_1}\leq(\gamma+c_1+c_2)(\|F_0\|_{X_2}+\|f_1\|_{L^\infty Y_{3+\delta}}+\|F_1\|_{L^\infty Y_{2+\delta}}).
\end{equation*}
By choosing the data small enough, we can apply Lemma \ref{uniquelem} to \eqref{v-u+Uequation} and deduce that the only solution within $L^\infty X_1$ is $w=0$. We thus obtain $v=u-U\in L^\infty X_{1+\delta}$ and
\begin{equation}\label{u-Uestimate}
\|u-U\|_{L^\infty X_{1+\delta}}\leq c(\|F_0\|_{X_2}+\|f_1\|_{L^\infty Y_{3+\delta}}+\|F_1\|_{L^\infty Y_{2+\delta}}).
\end{equation}
Combining \eqref{U-U0estimate} with \eqref{u-Uestimate}, we conclude Theorem \ref{mainthm}. 
\end{proof}

\section{Exterior Domain Case}

 Our main theorem, that is, Theorem \ref{mainthm} leads to a result on the asymptotic structure of solutions to the Navier-Stokes equations in an exterior domain. Using the momentum flux density tensor 
\begin{equation*}
\mathbb T(u,p):=\nabla u+(\nabla u)^\top-u\otimes u-pI,
\end{equation*}
where $(\nabla u)^\top$ stands for the transpose of $\nabla u$, we can write the first equation of \eqref{NSeq} as 
\begin{equation}
\partial_t u=\mathrm{div}\,\mathbb T(u,p)+f.  
\end{equation}
For simplicity, we assume that the data and solutions are smooth.

\begin{thm}\label{exteriortheorem}
Let $0<\delta<1$ and $R>0$. Let $f_0\in X_3$ be a smooth vector field satisfying \eqref{f0cond} and let $F_0\in X_2$ be a smooth homogeneous tensor field of degree $(-2)$. We assume that $f_1$ and $F_1$ are time-periodic with period $T>0$ as well as smooth in $\bbR\times\{|x|>R\}$ and that they satisfy 
\begin{equation*}
\sup_{t\in\bbR}\sup_{|x|>R}|x|^{3+\delta}|f_1(t,x)|+\sup_{t\in\bbR}\sup_{|x|>R}|x|^{2+\delta}|F_1(t,x)|<\infty.
\end{equation*}
Suppose that $u$ is a smooth time-periodic solution with period $T>0$, which enjoys
\begin{equation*}
\sup_{t\in\bbR}|u(t,x)|=O(|x|^{-1})\quad\text{as}\ |x|\rightarrow\infty,
\end{equation*}
to the Navier-Stokes equation
\begin{equation*}
\left\{
\begin{aligned}
\partial_t u-\Delta u+\nabla p+(u\cdot\nabla)u&=f_0+\mathrm{div}\,F_0+f_1+\mathrm{div}\,F_1 \\
\mathrm{div}\,u&=0
\end{aligned}
\right.\quad\text{in $\bbR\times\{|x|>R\}$}.
\end{equation*}
Set
\begin{align*}
\epsilon:=&\sup_{t\in\bbR}\sup_{|x|>R}|x||u(t,x)|+\sup_{|x|>R}|x|^3|f_0(x)|+\sup_{|x|>R}|x|^2|F_0(x)|\\&+\sup_{t\in\bbR}\sup_{|x|>R}|x|^{3+\delta}|f_1(t,x)|+\sup_{t\in\bbR}\sup_{|x|>R}|x|^{2+\delta}|F_1(t,x)|\\&+\sup_{t\in\bbR}\sup_{R<|x|<R+1}|\nabla u(t,x)|+\sup_{t\in\bbR}\sup_{R<|x|<R+1}|p(t,x)|<\infty.
\end{align*}
There exists $\epsilon_4>0$ and $c_4>0$ such that if $\epsilon<\epsilon_4$, then $u$ satisfies 
\begin{equation}\label{asymptoticestimate}
\sup_{t\in\bbR}|u(t,x)-U_0(x)|<\frac{c_4}{|x|^{1+\delta}}\epsilon\quad\text{for $|x|>R$},
\end{equation}
where $U_0$ is the $(-1)$-homogeneous solution of \eqref{U0eq} obtained in Theorem \ref{U0extthm} with
\begin{equation}\label{b}
b:=-\lim_{r\rightarrow\infty}\frac{1}{T}\int^T_0\int_{|x|=r}\frac{x}{|x|}\cdot(\mathbb T(u,p)+F_0)dSdt.
\end{equation}
\end{thm}

\begin{proof}[Proof of Theorem \ref{exteriortheorem}]
Using the radial function $\phi$ satisfying \eqref{introphi}, we define $\chi$ by
\begin{equation*}
\chi(t,x):=-\frac{1}{4\pi}\int_{\bbR^3}\frac{\nabla\phi(y)\cdot u(t,y)}{|x-y|}dy.
\end{equation*}
Then $\nabla\chi$ can be estimated as
\begin{align}
|\nabla\chi(t,x)|&=\left|\frac{1}{4\pi}\int_{\bbR^3}\frac{x-y}{|x-y|^3}\nabla\phi(y)\cdot u(t,y)dy\right|\notag\\
&\leq c\sup_{t\in\bbR}\sup_{R<|x|<R+1}|u(t,x)|\int_{R<|x|<R+1}\frac{1}{|x-y|^2}dy\notag\\
&\leq \frac{c}{1+|x|^{2}}\epsilon.\label{chiestimate}
\end{align}
The pair of $v=\phi u-\nabla\chi$ and $q=\phi p+\partial_t\chi$ obeys
\begin{equation}\label{cutoffequation}
\left\{\begin{aligned}
\partial_t v+v\cdot\nabla v-\Delta v +\nabla q &= \phi f_0+\mathrm{div}\,(\phi F_0)+f_1'+\mathrm{div}\,F_1'\\
\mathrm{div}\, v&=0
\end{aligned}\right.\quad\text{in $\bbR\times\bbR^3$},
\end{equation}
where
\begin{align*}
f_1'&:=\phi f_1-(\nabla\phi)\cdot (F_0+F_1)+(\phi^2-\phi)(u\cdot\nabla)u\\
&\qquad+2\phi(u\cdot\nabla\phi)u-2(\nabla\phi\cdot\nabla)u-(\Delta\phi)u+2\nabla(\nabla\phi\cdot u)+(\nabla\phi)p,\\
F_1'&:=\phi F_1-(\nabla\chi)\otimes(\phi u)-(\phi u)\otimes(\nabla\chi)+(\nabla\chi)\otimes(\nabla\chi).
\end{align*}
Since 
\begin{equation*}
\supp (\phi^2-\phi)\text{, }\supp\nabla\phi\subset\{R\leq|x|\leq R+1\},
\end{equation*}
we have
\begin{equation*}
|f_1'(t,x)|\leq \frac{c}{1+|x|^{3+\delta}}(\epsilon^2+\epsilon),
\end{equation*}
and by \eqref{chiestimate} we have
\begin{equation*}
|F_1'(t,x)|\leq \frac{c}{1+|x|^{2+\delta}}(\epsilon^2+\epsilon).
\end{equation*}
Therefore, if $\epsilon>0$ is sufficiently small, then it follows from Theorem \ref{extthm} and Theorem \ref{mainthm} with $f=\phi f_0+\mathrm{div}\,(\phi F_0)+\mathrm{div}\,(\phi F_0)+f_1'+\mathrm{div}\,F_1'$ that there exists a solution $w$ to \eqref{cutoffequation} which satisfies
\begin{equation*}
\sup_{t\in\bbR^3}|w(t,x)-U_0(x)|\leq \frac{c}{|x|^{1+\delta}}\quad\text{for }|x|>1,
\end{equation*} 
where $U_0$ is the unique solution obtained in Theorem \ref{U0extthm} for \eqref{U0eq} with
\begin{align*}
b&=\frac{1}{T}\int^T_0\int_{\bbR^3}f_1'dxdt.
\end{align*}
If we take even smaller $\epsilon>0$, then we can use Lemma \ref{uniquelem} to find that $v=w$ in $L^\infty X_1$. We thus get 
\begin{equation*}
\sup_{t\in\bbR^3}|v(t,x)-U_0(x)|\leq \frac{c}{|x|^{1+\delta}}\epsilon\quad\text{for }|x|>1.
\end{equation*} 
Since we know \eqref{chiestimate}, this implies \eqref{asymptoticestimate}.

By the divergence theorem, the quantity $b$ given by \eqref{b} can be computed as follows: From \eqref{cutoffequation}, we find
\begin{align*}
b&=\lim_{r\rightarrow \infty}\frac{1}{T}\int^T_0\int_{|x|\leq r}(\partial_tv-\mathrm{div}\, \mathbb T(v,q)-\phi f_0-\mathrm{div}(\phi F_0)-\mathrm{div} F_1')dxdt\\
&=\lim_{r\rightarrow \infty}\Big\{\frac{1}{T}\int^T_0\int_{|x|\leq r}(\partial_tv-\phi f_0)dxdt\\&\qquad-\frac{1}{T}\int^T_0\int_{|x|=r}\frac{x}{|x|}\cdot(\mathbb T(u-\nabla\chi,p+\partial_t\chi)+F_0+F_1')dSdt\Big\}.
\end{align*}
Because of the $T$-periodicity of $v$ and \eqref{f0cond} as well as the readiality of $\phi$, we are led to
\begin{equation*}
\int^T_0\int_{|x|\leq r}(\partial_t v-\phi f_0)\,dxdt=0.
\end{equation*}
On the other hand, since $F_0$ is $(-2)$-homogenious, $\chi$ is periodic with period $T$, and 
\begin{align*}
\nabla\chi=O(|x|^{-2}),\,\nabla^2\chi=O(|x|^{-3}),\,F_1=O(|x|^{2+\delta})\quad\text{as $|x|\rightarrow\infty$},
\end{align*}
we have
\begin{align*}
\lim_{r\rightarrow \infty}\int^T_0\int_{|x|= r}\frac{x}{|x|}\cdot (\mathbb T(u-\nabla\chi,p+&\partial_t\chi)+F_0+F_1')\,dSdt\\&=\lim_{r\rightarrow \infty}\int^T_0\int_{|x|=r}\frac{x}{|x|}\cdot (\mathbb T(u,p)+F_0)\,dSdt.\\
\end{align*}
Therefore, we obtain \eqref{b}.
We have completed the proof.

\end{proof}

\appendix
\refstepcounter{section}
\section*{Appendix}

\begin{lem}\label{kinji}
Suppose that $f\in L^1(\bbR^3)$ and that $\mathrm{supp}\,f\subset\bbR^3\setminus\{0\}$. Then, for any $\epsilon>0$ there exist numbers $\{a_n\}_{1\leq n\leq N}$ and functions $\{\varphi_{n}(r)\}_{1\leq n\leq N}\subset C^\infty_0((0,\infty))$, $\{\psi_{n}(\omega)\}_{1\leq n\leq N}\subset C^\infty(S^2)$ such that
\begin{equation*}
\int_{\bbR^3}|f-\sum_{n=1}^Na_n\varphi_{n}\psi_{n}|dx<\epsilon.
\end{equation*}
\end{lem}
\begin{proof}
It suffices to show the case $f\geq0$, which is assumed in what follows. 

\noindent{\it Step 1:} Consider the case where $f=\chi_G$ is a characteristic function of an open set $G$ which has finite measure $|G|<\infty$ and satisfies $0\notin\overline G$.
We denote the polar coordinate system by $(r,\theta,\phi)$. Define $\overline I_{n,j},\,\underline{I}_{n,j}\,(n\geq2,\,j\geq0)$ and $I_{n,j,k,l},\,(n\geq2,\,j\geq0,\,1\leq k\leq2^n-2,\,0\leq l\leq 2^n-1)$ by 
\begin{align*}
\overline I_{n,j}&=\Big\{(r,\theta,\phi);\,\frac{j}{2^n}<r\leq\frac{j+1}{2^n},\,0\leq\theta\leq\frac{\pi}{2^n}\Big\},\\
\underline I_{n,j}&=\Big\{(r,\theta,\phi);\,\frac{j}{2^n}<r\leq\frac{j+1}{2^n},\,\frac{2^n-1}{2^n}\pi<\theta\leq\pi\Big\},\\	
I_{n,j,k,l}&=\Big\{(r,\theta,\phi);\,\frac{j}{2^n}<r\leq\frac{j+1}{2^n},\,\frac{k}{2^n}\pi<\theta\leq\frac{(k+1)}{2^n}\pi,\,\frac{l}{2^n}2\pi<\phi\leq\frac{(l+1)}{2^n}2\pi\Big\},\\
\end{align*}
and set $\mathcal I_n=\{\overline I_{n,j},\,\underline I_{n,j},\,I_{n,j,k,l};\,j\geq0,\,1\leq k\leq2^n-2,\,0\leq l\leq 2^n-1\}$. Then the following properties hold:
\begin{itemize}
\item If $I\neq I'$ for $I,I'\in\mathcal I_n$, then $I\cap I'=\emptyset$.

\item If $I\in\mathcal I_n$ and $I'\in\mathcal I_{n'}$ satisfies $I\cap I'\neq\emptyset$, and if $n\geq n'$, then $I\subset I'$.

\item For any $x\in G$, there exists $I\in\bigcup_{n\geq1}\mathcal I_n$ such that $x\in I\subset G$.
\end{itemize}
Further, given $x\in G$, we take $I_x$ from $\{I\in\bigcup_{n\geq 1}\mathcal I_n;\, x\in I\subset G\}$ in such a way that $x\in I\in\mathcal I_n$ with the smallest $n$. Since the family $\mathcal I_G:=\{I_{x};\,x\in G\}$ consists of countable elements, we can rewrite it as $\mathcal I_G=\{I_n;\,n\in\mathbb{Z}_{\geq1}\}$ so that $I_n\cap I_{n'}=\emptyset$ if $n\neq n'$. It is clear that $G=\bigcup_{n\geq1}I_n$. Therefore, noting $|G|<\infty$, we know that for any $\epsilon>0$ there exists an integer $N\geq1$ such that 
\begin{equation*}
\Big|G\setminus\bigcup_{n\geq1}^NI_n\Big|<\frac{\epsilon}{2}.
\end{equation*}
From the definition of $I_n$, we can write $\chi_n$ of the form $\chi_{I_n}(r\omega)=\chi_{J_n}(r)\chi_{K_n}(\omega)$, where $J_n\subset (d(0,G),\infty)$ and $K_n\subset S^2$. For each $1\leq n\leq N$ there exist $\varphi_n\in C_0^\infty((0,\infty))$ and $\psi_n\in C^\infty(S^2)$ such that
\begin{equation*}
\int_{\bbR^3}|\chi_{J_n}\chi_{K_n}-\varphi_n\psi_n|dx<\frac{\epsilon}{2N}.
\end{equation*}
Then we have
\begin{equation*}
\int_{\bbR^3}|\chi_G-\sum_{n=1}^N\varphi_n\psi_n|dx\leq\int_{\bbR^3}|\chi_G-\sum_{n=1}^N\chi_{J_n}\chi_{K_n}|dx+\sum_{n=1}^N\int_{\bbR^3}|\chi_{J_n}\chi_{K_n}-\varphi_n\psi_n|dx\leq\epsilon.
\end{equation*}

\noindent{\it Step 2:} Consider the case where $f=\chi_E$ is a characteristic function of a set $E$ of finite measure such that $\overline E\subset\bbR^3\setminus\{0\}$.
Let $G$ be an open set such that $|G|<\infty$, $0\notin\overline G$, $E\subset G$, and $|G\setminus E|<\epsilon/2$. By Step1, we know that there exist finite number of functions $\{\varphi_n(r)\}_{1\leq n\leq N}\subset C_0^\infty((0,\infty))$ and $\{\psi_n(\omega)\}_{1\leq n\leq N}\subset C^\infty(S^2)$ such that
\begin{equation*}
\int_{\bbR^3}|\chi_G-\sum_{n=1}^N\varphi_n\psi_n|dx<\frac{\epsilon}
{2}.
\end{equation*}
Therefore, we have
\begin{equation*}
\int_{\bbR^3}|\chi_E-\sum_{n=1}^N\varphi_n\psi_n|dx\leq\int_{\bbR^3}|\chi_E-\chi_G|dx+\int_{\bbR^3}|\chi_G-\sum_{n=1}^N\varphi_n\psi_n|dx<\epsilon.
\end{equation*}

\noindent{\it Step 3:} Consider the general case $f\geq 0$ with $\mathrm{supp}\,f\subset\bbR^3\setminus\{0\}$. Since $f\in L^1(\bbR^3)$, we know that there exists a simple function $\sum_{n=1}^N a_n\chi_n$ with $a_n>0$ and $\chi_n$ being the characteristic function of a measurable set $E_n\subset \mathrm{supp}\,f$ with $|E_n|<\infty$ such that 
\begin{equation}\label{kinjiineq}
\int_{\bbR^3}|f-\sum_{n=1}^Na_n\chi_n|dx<\frac{\epsilon}{2}.
\end{equation}
From Step 2, it follows that there exist finite number of functions $\{\varphi_{n,m}(r)\}_{1\leq m\leq M_n}\subset C_0^\infty((0,\infty))$ and $\{\psi_{n,m}(\omega)\}_{1\leq m\leq M_n}\subset C^\infty(S^2)$ satisfying
\begin{equation*}
\int_{\bbR^3}|\chi_n-\sum_{m=1}^{M_n}\varphi_{n,m}\psi_{n,m}|dx<\frac{\epsilon}{2Na_n}.
\end{equation*}
This combined with \eqref{kinjiineq} implies that
\begin{align*}
\int_{\bbR^3}|f-\sum_{n=1}^N\sum_{m=1}^{M_n}a_n\varphi_{n,m}\psi_{n,m}|dx&\leq\int_{\bbR^3}|f-\sum_{n=1}^Na_n\chi_n|dx+\sum_{n=1}^Na_n\int_{\bbR^3}|\chi_n-\sum_{m=1}^{M_n}\varphi_{n,m}\psi_{n,m}|dx\\
&<\frac{\epsilon}{2}+\sum_{n=1}^{N}a_n\frac{\epsilon}{2Na_n}\\
&=\epsilon,
\end{align*}
which completes the proof.
\end{proof}

\noindent\textbf{Acknowledgements.} The author would like to thank Professor Toshiaki Hishida for his valuable advice.\\

\noindent\textbf{Data Availability Statement.} Data sharing not applicable to this article as no datasets were generated or analyzed during the current study.\\

\noindent\textbf{Declarations}

\noindent\textbf{Conflicts of Interest.} The author states that there is no conflict of interest.

\bibliographystyle{plain}

\end{document}